\documentclass{amsart}
\usepackage[margin=3.5cm]{geometry}
\usepackage[dvipsnames]{xcolor}
\usepackage{amsthm,amssymb,amsmath}
\usepackage{enumitem}
\usepackage{tikz}
\usepackage[colorlinks=true,citecolor=blue,linkcolor=BrickRed]{hyperref}
\newtheorem{theorem}{Theorem}[section]
\newtheorem{lemma}[theorem]{Lemma}

\newtheorem{proposition}[theorem]{Proposition}

\theoremstyle{remark}

\theoremstyle{definition}
\newtheorem{definition}[theorem]{Definition}
\newtheorem{construction}[theorem]{Construction}

\DeclareMathOperator{\Ind}{Ind}
\DeclareMathOperator{\reg}{reg}
\DeclareMathOperator{\nlp}{nlp}
\newcommand{\Htilde}{\widetilde H}
\newcommand{\RR}{\mathbb{R}}
\newcommand{\NN}{\mathbb{N}}

\title{Regularity jumps for powers of cover ideals of graphs}

\author[Chau]{Trung Chau}
\address{Department of Mathematics, University of Manitoba, 420 Machray Hall, 186 Dysart
Road, Winnipeg, MB R3T 2N2 Canada}
\email{chauchitrung1996@gmail.com}

\author{Nguyen Thu Hang}
\address{Thai Nguyen University of Sciences, Phan Dinh phung Ward, Thai Nguyen, Vietnam}
\email{hangnt@tnus.edu.vn}

\author{Thanh Vu}
\address{Institute of Mathematics, VAST, 18 Hoang Quoc Viet, Hanoi, Vietnam}
\email{vuqthanh@gmail.com}


\begin{document}
\begin{abstract}
Let $G$ be a graph and $J(G)$ denote its cover ideal in a polynomial ring $S$. We construct Cohen--Macaulay graphs $G$ for which $\reg(J(G)^s) - s\omega(G)$ can be arbitrarily large for any fixed integer $s \geq 2$, where $\omega(G)$ denotes the maximum size of a minimal vertex cover of $G$. For a nonzero homogeneous ideal $I$ of $S$, we define
\[
\nlp(I) = \inf \{ s \ge 1 \mid I^s \text{ is not componentwise linear} \}.
\]
We then construct Cohen--Macaulay graphs $G$ for which $\nlp(J(G))$ can take any integer value $r \ge 2$. These constructions answer a question of Mohammadi in the negative.
\end{abstract}

\maketitle

\section{Introduction} 
Let $S = \mathrm{k}[x_1,\ldots,x_n]$ be a standard graded polynomial ring over a field $\mathrm{k}$. All powers in this paper are ordinary powers. A nonzero homogeneous ideal $I\subseteq S$ is called \emph{componentwise linear} if, for each $d$ with $I_d\ne0$, the ideal generated by its degree-$d$ elements has a $d$-linear resolution; see \cite{HH_comp,CV}. For an ideal generated in a single degree, this is equivalent to having a linear resolution. For a squarefree monomial ideal $I$, componentwise linearity is equivalent to $S/I^\vee$ being sequentially Cohen--Macaulay, and a linear resolution is equivalent to $S/I^\vee$ being Cohen--Macaulay, where $I^\vee$ denotes the Alexander dual ideal \cite{ER,HH_comp}; see \cite{FV} for this correspondence for edge ideals and cover ideals of graphs. The \emph{nonlinear power index} of a nonzero homogeneous ideal $I$ is
\[
\nlp(I) = \inf \{ s \ge 1 \mid I^s \text{ is not componentwise linear} \}.
\]
Here $\inf\varnothing=\infty$. For an equigenerated ideal this index is the first exponent at which a nonlinear syzygy appears. Herzog, Hibi, and Zheng \cite{HHZ} showed that if the edge ideal $I(G)$ of a graph $G$ has a linear resolution, then all of its powers also have linear resolutions. In other words, either $\nlp(I(G)) = 1$ or $\nlp(I(G)) = \infty$. This dichotomy does not hold for non-quadratic monomial ideals \cite{C,S}. In particular, Conca \cite{C} showed that $\nlp(I)$ can be any positive integer for monomial ideals $I$.

Mohammadi's question \cite{M} can be rephrased as asking whether $\nlp(J(G)) = \infty$ whenever $G$ is Cohen--Macaulay. This question is closely related to a conjecture of Herzog, Hibi, and Ohsugi \cite{HHO}, which states that $\nlp(J(G)) = \infty$ whenever $G$ is chordal; see \cite{HaVT} for a survey of this conjecture and related problems. Positive results in this direction are known for Cohen--Macaulay chordal graphs \cite{HHO}, Cohen--Macaulay bipartite graphs \cite{HH}, and Cohen--Macaulay cactus graphs \cite{M,LWcorr}. Bijender, Kumar, and Kumar proved componentwise linearity of all powers for cover ideals of simplicial trees \cite{BKK}. Further results on componentwise linearity of powers of cover ideals can be found in \cite{LW,SS}, and the regularity of symbolic powers of monomial ideals, which include cover ideals, is studied in \cite{DHNT}.

Recently, Hang and Vu~\cite{HV} constructed chordal graphs whose cover ideals have powers that are not componentwise linear, thereby disproving the Herzog--Hibi--Ohsugi conjecture. A key idea in their construction is to transfer a topological obstruction from the independence complex of a graph $F$ to the upper Koszul complex of a multidegree of powers of the cover ideal arising from a companion construction. In this paper, we partially adapt this idea to construct Cohen--Macaulay graphs $G$ whose cover ideals have powers without a linear resolution. Our first construction produces Cohen--Macaulay graphs with an arbitrarily large jump in the regularity of their cover ideals from the second power onward.

\begin{construction}\label{con1}
Let $m \ge 1$ be an integer. Take pairwise disjoint connected Cohen--Macaulay bipartite graphs $B_1, \ldots, B_{m+1}$ with bipartitions $V(B_j) = U_j \sqcup W_j$ satisfying the conditions of Theorem~\ref{thm:poset}, where $U_j = \{u_{j,1}, \ldots, u_{j,n_j}\}$ and $W_j = \{w_{j,1}, \ldots, w_{j,n_j}\}$ with $n_j \ge 2$ for all $2 \le j \le m$. The labeling is the one in Theorem~\ref{thm:poset}, with $U_j$ and $W_j$ playing the roles of $X$ and $Y$, respectively: the edges $\{u_{j,i}, w_{j,i}\}$ form the unique perfect matching of $B_j$, and $\{u_{j,i}, w_{j,k}\} \in E(B_j)$ only if $i \le k$. Select matching indices:
\begin{enumerate}
    \item $\omega_1^R \in \{1, \ldots, n_1\}$ in $B_1$;
    \item $\omega_j^L \neq \omega_j^R \in \{1, \ldots, n_j\}$ in $B_j$ for $2 \le j \le m$;
    \item $\omega_{m+1}^L \in \{1, \ldots, n_{m+1}\}$ in $B_{m+1}$.
\end{enumerate}
For each $1 \le i \le m$, we connect $B_i$ to $B_{i+1}$ by adjoining four new vertices $t_{i,1}, \ldots, t_{i,4}$ and the following nine edges:
\begin{align*}
&\{t_{i,1}, t_{i,2}\}, \{t_{i,1}, w_{i, \omega_i^R}\}, \{t_{i,1}, w_{i+1, \omega_{i+1}^L}\}, \{t_{i,2}, u_{i, \omega_i^R}\}, \{t_{i,2}, u_{i+1, \omega_{i+1}^L}\}, \\
&\{t_{i,3}, w_{i, \omega_i^R}\}, \{t_{i,3}, u_{i+1, \omega_{i+1}^L}\}, \{t_{i,4}, u_{i, \omega_i^R}\}, \{t_{i,4}, w_{i+1, \omega_{i+1}^L}\}.
\end{align*}
\end{construction}

\begin{theorem}\label{thm:chain}
The graph $G$ in Construction~\ref{con1} is connected, unmixed, and vertex decomposable. Furthermore, $\reg(J(G)^s) - s \omega(G) \ge m$ for every $s \ge 2$, where $\omega(G)$ denotes the maximum size of a minimal vertex cover of $G$.
\end{theorem}

Our second construction realizes every integer $r \ge 2$ as the nonlinear power index for the cover ideal of a Cohen--Macaulay graph.

\begin{construction}\label{con2}
Fix $r \ge 2$. Let $G_r$ be the graph on $2r+4$ vertices $X \sqcup T$, where
\[
X = \{x_1,\ldots,x_{2r}\} \quad \text{and} \quad T = \{a,b,c,d\},
\]
with edges:
\begin{enumerate}
    \item the cycle edges $\{x_i,x_{i+1}\}$ for $1\le i<2r$, together with $\{x_{2r},x_1\}$,
    \item $\{a,x_1\},\ldots,\{a,x_{2r-2}\}$, $\{b,x_{2r-2}\},\{b,x_{2r-1}\},\{c,x_{2r-1}\},\{c,x_{2r}\},\{d,x_{2r}\},\{d,x_1\}$,
    \item $\{a,b\},\{a,c\},\{a,d\},\{b,c\},\{c,d\}$.
\end{enumerate}
Let $H_r = \overline{G_r}$ be the complement graph of $G_r$.
\end{construction}

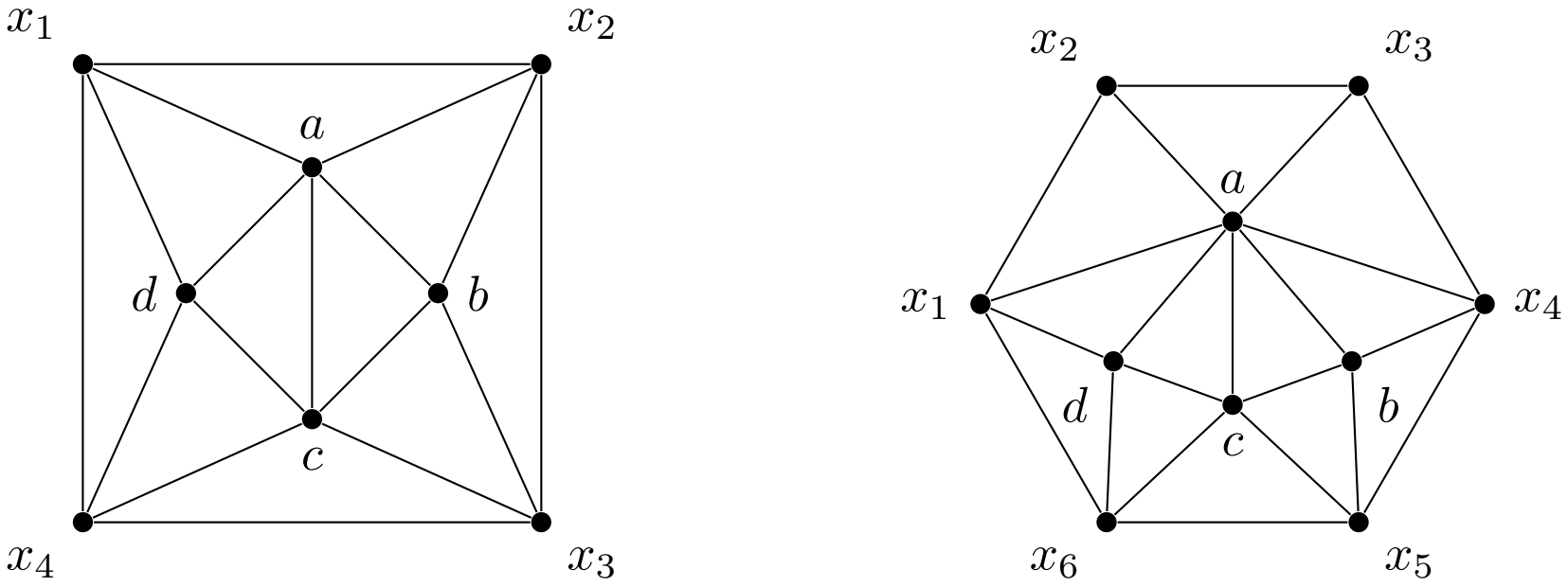
\begin{figure}[ht]
\centering
\begin{tikzpicture}[scale=1.6]
  \node[circle, fill=black, inner sep=0pt, minimum size=4pt, label=above left:$x_1$]  (x1) at (-1, 1) {};
  \node[circle, fill=black, inner sep=0pt, minimum size=4pt, label=above right:$x_2$] (x2) at ( 1, 1) {};
  \node[circle, fill=black, inner sep=0pt, minimum size=4pt, label=below right:$x_3$] (x3) at ( 1,-1) {};
  \node[circle, fill=black, inner sep=0pt, minimum size=4pt, label=below left:$x_4$]  (x4) at (-1,-1) {};
  \node[circle, fill=black, inner sep=0pt, minimum size=4pt, label=above:$a$] (a) at ( 0, 0.55) {};
  \node[circle, fill=black, inner sep=0pt, minimum size=4pt, label=right:$b$] (b) at ( 0.55, 0) {};
  \node[circle, fill=black, inner sep=0pt, minimum size=4pt, label=below:$c$] (c) at ( 0,-0.55) {};
  \node[circle, fill=black, inner sep=0pt, minimum size=4pt, label=left:$d$]  (d) at (-0.55, 0) {};

  \draw (x1) -- (x2) -- (x3) -- (x4) -- (x1);
  \draw (a) -- (b) -- (c) -- (d) -- (a);
  \draw (a) -- (c);
  \draw (x1) -- (a) (x2) -- (a)
        (x2) -- (b) (x3) -- (b)
        (x3) -- (c) (x4) -- (c)
        (x4) -- (d) (x1) -- (d);
\end{tikzpicture}
\hspace{1.5cm}
\begin{tikzpicture}[scale=1.6]
  \node[circle, fill=black, inner sep=0pt, minimum size=4pt, label=left:$x_1$]        (x1) at (180:1.1) {};
  \node[circle, fill=black, inner sep=0pt, minimum size=4pt, label=above left:$x_2$]  (x2) at (120:1.1) {};
  \node[circle, fill=black, inner sep=0pt, minimum size=4pt, label=above right:$x_3$] (x3) at ( 60:1.1) {};
  \node[circle, fill=black, inner sep=0pt, minimum size=4pt, label=right:$x_4$]       (x4) at (  0:1.1) {};
  \node[circle, fill=black, inner sep=0pt, minimum size=4pt, label=below right:$x_5$] (x5) at (-60:1.1) {};
  \node[circle, fill=black, inner sep=0pt, minimum size=4pt, label=below left:$x_6$]  (x6) at (-120:1.1) {};
  \node[circle, fill=black, inner sep=0pt, minimum size=4pt, label=above:$a$]       (a) at ( 0,    0.36) {};
  \node[circle, fill=black, inner sep=0pt, minimum size=4pt, label=below right:$b$] (b) at ( 0.52,-0.25) {};
  \node[circle, fill=black, inner sep=0pt, minimum size=4pt, label=below:$c$]       (c) at ( 0,   -0.44) {};
  \node[circle, fill=black, inner sep=0pt, minimum size=4pt, label=below left:$d$]  (d) at (-0.52,-0.25) {};

  \draw (x1) -- (x2) -- (x3) -- (x4) -- (x5) -- (x6) -- (x1);
  \draw (a) -- (x1) (a) -- (x2) (a) -- (x3) (a) -- (x4)
        (a) -- (b)  (a) -- (c)  (a) -- (d);
  \draw (b) -- (x4) (b) -- (x5) (b) -- (c);
  \draw (c) -- (x5) (c) -- (x6) (c) -- (d);
  \draw (d) -- (x1) (d) -- (x6);
\end{tikzpicture}
\caption{The graphs $G_2$ (left) and $G_3$ (right) from Construction~\ref{con2}. Theorem~\ref{thm_high_power} concerns their complements $H_2$ and $H_3$.}\label{fig:G2G3}
\end{figure}

Roughly speaking, the graph $G_r$ is a diamond graph induced by $T$ inside a $2r$-cycle induced by $X$, with some edges between the two. Figure~\ref{fig:G2G3} shows $G_2$ and $G_3$.

\begin{theorem}\label{thm_high_power}
The graph $H_r$ from Construction~\ref{con2} satisfies the following properties:
\begin{enumerate}
    \item $H_r$ is connected and unmixed, with $\alpha(H_r) = 3$ and $\omega(H_r) = 2r+1$.
    \item For every $1 \le s \le r-1$, $J(H_r)^s$ has linear quotients.
    \item For every $s \ge r$, $J(H_r)^s$ is not linearly presented.
\end{enumerate}
In particular, $H_r$ is Cohen--Macaulay over every field and $\nlp(J(H_r)) = r$.
\end{theorem}

The paper is organized as follows. In Section~\ref{sec_pre}, we recall basic notions: vertex decomposability, linear quotients, and upper Koszul complexes. In Section~\ref{sec_second_power}, we prove Theorem~\ref{thm:chain}, and in Section~\ref{sec_high_power}, we prove Theorem~\ref{thm_high_power}.

\noindent\textbf{Acknowledgment.} Chau gratefully acknowledges that this research was supported in part by the Pacific Institute for the Mathematical Sciences and a grant from the Simons Foundation International [SFI-MPS-T-Institutes-00020822, OY]. Hang and Vu are partially supported by the National Foundation for Science and Technology Development under grant number NAFOSTED-TT-NCB-DL-2026-011.

\noindent\textbf{AI Disclosure.} The proof of Lemma~\ref{lem:smaller-x-weight} was suggested to us by ChatGPT-6.2 Sol, which we also used to fill in details and check arguments.

\section{Preliminaries}\label{sec_pre}
\subsection{Monomial notation}\label{subsec:notation}
Let $V$ be a finite set of vertices and $S=\mathrm{k}[y \mid y\in V]$. Let $\RR^V$ be the real vector space with basis the unit vectors $\mathbf{e}_y$, $y\in V$, and let $\NN=\{0,1,2,\ldots\}$. For a vector $\mathbf{v}\in\RR^V$, we write $v(y)$ for its $y$-coordinate. For an exponent vector $\mathbf{v}\in\NN^V$, we write
\[
\mathbf{x}^{\mathbf{v}}=\prod_{y\in V} y^{v(y)}\in S.
\]
For a subset $A\subseteq V$, we write $\mathbf{1}_A=\sum_{y\in A}\mathbf{e}_y$ for its indicator vector and $\mathbf{x}^A=\mathbf{x}^{\mathbf{1}_A}=\prod_{y\in A}y$ for the corresponding squarefree monomial.

\subsection{Graphs and their cover ideals}
Our initial graphs are finite and simple and have no isolated vertices. The induced subgraphs used in recursive arguments may have isolated vertices. For a graph $G$, let $V(G)$ and $E(G)$ denote its vertex set and edge set, respectively. A subset of vertices is a \emph{clique} if its vertices are pairwise adjacent, and it is \emph{independent} if no two of its vertices are adjacent. The independence number $\alpha(G)$ is the maximum cardinality of an independent set in $G$. For $A \subseteq V(G)$, its closed neighborhood is defined as
\[
N_G[A] = A \cup \{v \in V(G) \mid \{u, v\} \in E(G) \text{ for some } u \in A\},
\]
and $G - A$ denotes the induced subgraph on $V(G) \setminus A$. For a vertex $v$, we write $G - v = G - \{v\}$ and $N_G[v] = N_G[\{v\}]$, and we denote by $N_G(v) = N_G[v] \setminus \{v\}$ its open neighborhood.

\begin{definition} A graph $G$ is said to be unmixed (well-covered) if every maximal independent set of $G$ has the same size $\alpha(G)$.    
\end{definition}

A \emph{vertex cover} of $G$ is a subset of vertices that intersects every edge of $G$. A vertex cover is \emph{minimal} if no proper subset is a vertex cover. We write $\omega(G)$ for the maximum size of a minimal vertex cover of $G$. Since the minimal vertex covers of $G$ are exactly the complements of its maximal independent sets, $G$ is unmixed if and only if all its minimal vertex covers have the same size, or equivalently, its independence complex $\Ind(G)$, whose faces are the independent sets of $G$, is pure. Using the notation of Section~\ref{subsec:notation} with $V=V(G)$, the \emph{cover ideal} $J(G)\subseteq S$ is defined as
\[
J(G) = \bigcap_{\{u,v\} \in E(G)} (u, v) = \left( \mathbf{x}^{C} \;\middle|\; C \text{ is a minimal vertex cover of } G \right).
\]

\subsection{Simplicial complexes}
A \emph{simplicial complex} $\Delta$ on a finite vertex set is a collection of subsets that is closed under inclusion. The maximal elements of $\Delta$ are called its \emph{facets}, and its dimension is defined by $\dim \Delta = \max\{|B| - 1 \mid B \in \Delta\}$. A simplicial complex is \emph{pure} if all of its facets have the same cardinality. Throughout, we use reduced simplicial homology $\Htilde_j(\Delta; \mathrm{k})$ with coefficients in the field $\mathrm{k}$. By convention, the void complex $\varnothing$ has trivial reduced homology in all degrees, whereas $\Htilde_{-1}(\{\varnothing\}; \mathrm{k}) \cong \mathrm{k}$.

\subsection{Upper Koszul complexes and Betti numbers}
Let $S=\mathrm{k}[y\mid y\in V]$ be as in Section~\ref{subsec:notation}. For a monomial ideal $L\subseteq S$ and a monomial $M$, the multigraded Betti number of $L$ in degree $M$ is defined by
\[
\beta_{p,M}(L) = \dim_{\mathrm{k}} \operatorname{Tor}_p^S(L, \mathrm{k})_M.
\]
The graded Betti numbers and the Castelnuovo--Mumford regularity of $L$ are given by
\[
\beta_{p,j}(L) = \sum_{\deg M = j} \beta_{p,M}(L) \qquad \text{and} \qquad \reg(L) = \max\{j - p \mid \beta_{p,j}(L) \neq 0\}.
\]
If $L$ is generated in degree $d$, it is \emph{linearly presented} when $\beta_{1,j}(L)=0$ for $j\ne d+1$. The \emph{upper Koszul complex} of $L$ at $M$ is defined as
\[
\mathcal{K}^M(L) =
\left\{\sigma \subseteq V \;\middle|\;
 \mathbf{x}^{\sigma} \text{ divides } M \text{ and }
 \frac{M}{\mathbf{x}^{\sigma}} \in L\right\}.
\]
The following result is \cite[Theorem~2.2]{BCP}.

\begin{lemma}\label{lem:koszul}
For every $p \ge 0$,
\[
\beta_{p,M}(L) = \dim_{\mathrm{k}} \Htilde_{p-1}(\mathcal{K}^M(L); \mathrm{k}).
\]
\end{lemma}

\subsection{Linear quotients}
Herzog and Takayama \cite{HT} introduced the notion of ideals with linear quotients and proved that, in this case, a minimal free resolution can be constructed using iterated mapping cones. In particular, if all minimal generators have the same degree, the ideal has a linear resolution.

\begin{definition}
Let $I=(u_1,\ldots,u_s)$ be a monomial ideal with ordered minimal generators $u_1,\ldots,u_s$. We say that $I$ has \emph{linear quotients} with respect to this ordering if, for every $j=2,\ldots,s$, the colon ideal
\[
(u_1,\ldots,u_{j-1}):u_j
\]
is generated by variables.
\end{definition}

For an unmixed graph $G$, the cover ideal $J(G)$ has linear quotients if and only if $\Ind(G)$ is shellable \cite[Theorem~1.4(c)]{HHZ_dirac}. Vertex decomposability implies shellability \cite{PB}. We use the following recursive description of vertex decomposability.

\begin{definition}
A graph $G$ is said to be \emph{vertex decomposable} if either:
\begin{itemize}
    \item $G$ is totally disconnected (that is, has no edges), or
    \item there exists a vertex $v \in V(G)$ such that:
    \begin{enumerate}
        \item $G - v$ and $G - N_G[v]$ are both vertex decomposable, and
        \item no independent set in $G - N_G[v]$ is a maximal independent set in $G - v$.
    \end{enumerate}
\end{itemize}
A vertex $v$ satisfying the above conditions is called a \emph{shedding vertex} of $G$.
\end{definition}

The following lemmas are standard; see e.g. \cite[Lemma 20]{W}, \cite{VT}. 
\begin{lemma}\label{lem:disjoint_union} Let $G = G_1 \sqcup G_2$ be the disjoint union of two graphs $G_1$ and $G_2$. Then $\alpha(G) = \alpha(G_1) + \alpha(G_2)$ and $G$ is vertex decomposable if and only if $G_1$ and $G_2$ are vertex decomposable.    
\end{lemma}

\begin{lemma}\label{lem:shedding_criterion} Let $G$ be a simple graph. Assume that $v$ is a non-isolated vertex of $G$ such that $G - v$ and $G -N_G[v]$ are unmixed and vertex decomposable with $\alpha(G-v) = \alpha(G-N_G[v]) + 1$. Then $G$ is unmixed with $\alpha(G) = \alpha(G-v)$, vertex decomposable and $v$ is a shedding vertex of $G$.
\end{lemma}
\begin{proof}
    Let $I$ be a maximal independent set of $G$. If $v\in I$, then $I\setminus\{v\}$ is a maximal independent set of $G-N_G[v]$, hence $|I| = \alpha(G-N_G[v]) + 1 =\alpha(G-v)$. If $v\notin I$, then $I$ is a maximal independent set of $G-v$, hence again $|I| = \alpha(G-v)$. Thus $G$ is unmixed with the stated independence number. Moreover, every independent set of $G-N_G[v]$ has size at most $\alpha(G-N_G[v])<\alpha(G-v)$. Since $G-v$ is unmixed, no such set is maximal in $G-v$. Hence $v$ is a shedding vertex, and the conclusion follows from the definition.
\end{proof}

\subsection{Cohen--Macaulay bipartite graphs}
We say that a graph $G$ is \emph{Cohen--Macaulay} if the corresponding quotient ring $S/I(G)$ is Cohen--Macaulay, where $I(G)$ is its edge ideal. Herzog and Hibi \cite[Theorem~3.4]{HH} proved the following characterization of Cohen--Macaulay bipartite graphs.

\begin{theorem}\label{thm:poset}
Let $G$ be a nonempty bipartite graph without isolated vertices, with bipartition $V(G) = X \sqcup Y$. Then $G$ is Cohen--Macaulay if and only if $|X| = |Y| = n$ for some integer $n \ge 1$ and the vertices can be labeled as $X = \{x_1, \ldots, x_n\}$ and $Y = \{y_1, \ldots, y_n\}$ such that:
\begin{enumerate}
    \item $\{x_i, y_i\} \in E(G)$ for all $1 \le i \le n$;
    \item if $\{x_i, y_j\} \in E(G)$, then $i \le j$;
    \item if $\{x_i, y_j\} \in E(G)$ and $\{x_j, y_k\} \in E(G)$, then $\{x_i, y_k\} \in E(G)$.
\end{enumerate}
\end{theorem}

In particular, by conditions~(1) and~(2), every Cohen--Macaulay bipartite graph without isolated vertices has a unique perfect matching, namely $\{x_1y_1,\ldots,x_ny_n\}$.

We will use the following lemma in the next section.
\begin{lemma}\label{lem:extension}
Let $G$ be a Cohen--Macaulay bipartite graph with a bipartition $V(G) = X \sqcup Y$ as in Theorem~\ref{thm:poset}. Let $q$ be an index with $1 \le q \le n$.
\begin{enumerate}
    \item Let $G^{(1)}$ be the graph obtained by attaching the leaf edges $\{x_q, a\}$ and $\{y_q, b\}$ to $G$. Then $G^{(1)}$ is Cohen--Macaulay bipartite, and each edge $\{x_i, y_i\}$ with $i \neq q$ remains a matching edge in $G^{(1)}$.
    \item Let $G^{(2)}$ be the graph obtained by adjoining four new vertices $s_1, s_2, s_3, s_4$ and five new edges $\{s_1, s_2\}$, $\{s_1, y_q\}$, $\{s_2, x_q\}$, $\{s_3, x_q\}$, and $\{s_4, y_q\}$ to $G$. Then $G^{(2)}$ is Cohen--Macaulay bipartite, and each edge $\{x_i, y_i\}$ with $i \neq q$ remains a matching edge in $G^{(2)}$.
\end{enumerate}
\end{lemma}
\begin{proof}
\noindent\textbf{(1)} Label the matching pairs of $G^{(1)}$ by $(x'_0,y'_0)=(x_q,a)$, $(x'_i,y'_i)=(x_i,y_i)$ for $i\ne q$, and $(x'_{n+1},y'_{n+1})=(b,y_q)$. Order the indices with $0$ first, the old indices $i\ne q$ in their original order, and $n+1$ last, and then reindex them consecutively. All edges go from an earlier matching index to a later or equal one. The old edges retain condition~(3) of Theorem~\ref{thm:poset}. If a two-edge chain starts at $0$ and passes through an old index $i$, the required edge follows from $x_qy_i,x_iy_j\in E(G)\Rightarrow x_qy_j\in E(G)$. The case of a chain ending at $n+1$ follows similarly. The edge $x'_0y'_{n+1}=x_qy_q$ is already present. These observations verify all three conditions of Theorem~\ref{thm:poset}.

\smallskip
\noindent\textbf{(2)} Use the matching pairs $(x_q,s_3)$, $(s_1,s_2)$, $(x_i,y_i)$ for $i\ne q$, and $(s_4,y_q)$, in that order, keeping the old indices in their original order. The first new pair precedes all the others, and the last new pair follows all the others. Apart from its matching edge, the middle new pair $(s_1,s_2)$ has an incoming edge only from the first new pair and an outgoing edge only to the last new pair. The edge joining the first to the last is $x_qy_q$. All remaining instances of condition~(3) are those verified in part~(1). Thus Theorem~\ref{thm:poset} applies. In both constructions, all pairs $(x_i,y_i)$ with $i\ne q$ remain in the indicated perfect matching.
\end{proof}

\section{Large regularity excess for powers of cover ideals}\label{sec_second_power}
In this section, we prove Theorem~\ref{thm:chain}.

\begin{proposition}\label{prop:chain-graph}
The chain graph $G = G(B_1,\ldots,B_{m+1})$ in Construction~\ref{con1} is connected, unmixed, and vertex decomposable with \[
\alpha(G) = n + m,
\]
where $n = n_1 + \cdots + n_{m+1}$.
\end{proposition}

\begin{proof}
We induct on the pair $(m,n_1)$, ordered lexicographically. For the induction, we allow the blocks to be disconnected and allow $m=0$. We prove that the graph is unmixed and vertex decomposable with independence number $n+m$. Connectedness will follow at the end for the blocks in Construction~\ref{con1}.

The base case $m=0$ is immediate, as there is no gluing. The single block is a Cohen--Macaulay bipartite graph, hence unmixed and vertex decomposable by \cite[Corollary~2.12]{VT}, with independence number $n$. The empty graph has independence number $0$.

Now assume $m\ge1$. Let $q=\omega_1^R$ be the index of its selected matching edge, and set
\[
 S_1=\{j:\{u_{1,1},w_{1,j}\}\in E(B_1)\}.
\]
Thus $S_1$ is the index set of neighbors of $u_{1,1}$ in $B_1$. Let $B'_1 = B_1 - \{u_{1,1}, w_{1,1}\}$. Then $B'_1$ is a Cohen--Macaulay bipartite graph with $\alpha(B'_1) = n_1 - 1$. Let $B''_1 = B_1 - \bigcup_{j \in S_1}\{u_{1,j}, w_{1,j}\}$. Then $B_{1}''$ is a Cohen--Macaulay bipartite graph with $\alpha(B_1'') = n_1 - |S_1|$.

For $a=1,2$, let $B_2^{(a)}$ be the extension of $B_2$ in part~$(a)$ of Lemma~\ref{lem:extension}, applied at the matching edge with index $\omega_2^L$. The selected matching edge with index $\omega_2^R$, when present, is distinct from this edge and remains a matching edge. Hence the induction hypothesis applies to the tail $G(B_2^{(a)},B_3,\ldots,B_{m+1})$, which has $m-1$ connections and independence number $n-n_1+m+a-1$. We write $K_1^b$ for the disjoint union of $b$ isolated vertices.

\smallskip
\noindent\textbf{Case 1.} Suppose $q \notin S_1$.  We have $G - u_{1,1} \cong K_1 \sqcup G(B'_1, B_2, \ldots, B_{m+1})$. By induction and Lemma~\ref{lem:disjoint_union}, $G - u_{1,1}$ is unmixed and vertex decomposable with $\alpha(G - u_{1,1}) = 1 + (n_1 - 1) + n_2 + \cdots + n_{m+1} + m = n + m$.  In $G - N_G[u_{1,1}]$, the vertices $u_{1,j}$ with $j \in S_1 \setminus \{1\}$ are isolated by Theorem~\ref{thm:poset}. Then 
$$G - N_G[u_{1,1}] \cong K_1^{|S_1|-1} \sqcup G(B''_1, B_2, \ldots, B_{m+1}).$$ 
Hence, by induction and Lemma~\ref{lem:disjoint_union}, $G - N_G[u_{1,1}]$ is unmixed and vertex decomposable with independence number $(|S_1| - 1) + (n_1 - |S_1|) + n_2 + \cdots + n_{m+1} + m = n + m - 1$. Thus Lemma~\ref{lem:shedding_criterion} applies to $u_{1,1}$.

\smallskip
\noindent\textbf{Case 2.} Suppose $q \in S_1$ and $q \neq 1$. The deletion of $u_{1,1}$ is treated as in Case~1. In $G - N_G[u_{1,1}]$, the vertices $u_{1,j}$ with $j \in S_1 \setminus \{1,q\}$ are isolated. Set $H = G - N_G[u_{1,1}] - \{u_{1,j} : j \in S_1 \setminus \{1,q\}\}$. We show that $u_{1,q}$ is a shedding vertex of $H$. Note that $N_H[u_{1,q}] = \{u_{1,q}, t_{1,2}, t_{1,4}\}$. We have 
$$H - u_{1,q} \cong B''_1 \sqcup G(B_2^{(2)}, B_3, \ldots, B_{m+1}).$$ 
Hence, by induction and Lemma~\ref{lem:disjoint_union}, $H - u_{1,q}$ is unmixed and vertex decomposable with $\alpha(H - u_{1,q}) = n_1 - |S_1| + n_2 + 2 + n_3 + \cdots + n_{m+1} + (m-1) = n + m - |S_1| + 1$. Furthermore, 
$$H - N_H[u_{1,q}] \cong B''_1 \sqcup G(B_2^{(1)}, B_3, \ldots, B_{m+1}).$$ 
Thus $H - N_H[u_{1,q}]$ is unmixed and vertex decomposable with independence number $n + m - |S_1|$. By Lemma~\ref{lem:shedding_criterion}, $H$ is unmixed and vertex decomposable with independence number $n + m - |S_1| + 1$. Restoring the $|S_1|-2$ isolated vertices, we obtain that $G - N_G[u_{1,1}]$ is unmixed and vertex decomposable with independence number $n + m - 1$. Since $\alpha(G-u_{1,1})=n+m$, Lemma~\ref{lem:shedding_criterion} applies to $u_{1,1}$.

\smallskip
\noindent\textbf{Case 3.} Suppose $q = 1$. We show that $w_{1,1}$ is a shedding vertex of $G$. We have $N_G[w_{1,1}] = \{w_{1,1}, u_{1,1}, t_{1,1}, t_{1,3}\}$. Hence $G - N_G[w_{1,1}] \cong B'_1 \sqcup G(B_2^{(1)}, B_3, \ldots, B_{m+1})$, so it is unmixed and vertex decomposable with independence number $n + m - 1$. Let $H = G - w_{1,1}$. We show that $u_{1,1}$ is a shedding vertex of $H$. Indeed, 
$$H - u_{1,1} \cong B'_1 \sqcup G(B_2^{(2)}, B_3, \ldots, B_{m+1}),$$ 
which is unmixed and vertex decomposable with independence number $n + m$. Finally, $H - N_H[u_{1,1}]$ leaves the vertices $u_{1,j}$ for $j \in S_1 \setminus \{1\}$ isolated, and the remaining subgraph is isomorphic to $B''_1 \sqcup G(B_2^{(1)}, B_3, \ldots, B_{m+1})$. Hence, by induction and Lemma~\ref{lem:disjoint_union}, $H - N_H[u_{1,1}]$ is unmixed and vertex decomposable with independence number $(|S_1|-1)+(n_1-|S_1|)+(n-n_1+m)=n+m-1$. Lemma~\ref{lem:shedding_criterion} applied to $u_{1,1}$ in $H$ gives that $H$ is unmixed and vertex decomposable with $\alpha(H)=n+m$. Applying the same lemma to $w_{1,1}$ in $G$ now gives the required conclusion.

This completes the induction. Finally, each block in Construction~\ref{con1} is connected, and each connection joins consecutive blocks. Hence $G$ is connected.
\end{proof}

\begin{proof}[Proof of Theorem \ref{thm:chain}]
By Proposition~\ref{prop:chain-graph}, the graph $G$ is connected, unmixed, and vertex decomposable. In particular, its independence complex is pure and shellable, so $G$ is Cohen--Macaulay over every field. Let $n=\sum_{i=1}^{m+1} n_i$. Since $|V(G)|=2n+4m$ and $\alpha(G)=n+m$, every minimal vertex cover has size $d=n+3m=\omega(G)$.

Fix an integer $s\ge2$. Let $U = \bigsqcup_{i=1}^{m+1} U_i$ and $W = \bigsqcup_{i=1}^{m+1} W_i$. We use the notation of Section~\ref{subsec:notation} with $V=V(G)$. Take
\[
 \boldsymbol\eta_s=(s-1)\mathbf1_U+\mathbf1_W
             +(s-2)\sum_{k=1}^{m}\mathbf e_{t_{k,1}},
 \qquad m_s=\mathbf x^{\boldsymbol\eta_s},
 \qquad M_s=\frac{(\mathbf{x}^{V(G)})^s}{m_s}.
\]
Every coordinate of $\boldsymbol\eta_s$ is between zero and $s$, and
\[
 \deg M_s=s(2n+4m)-sn-m(s-2)=sd+2m.
\]
We prove that
\begin{equation}\label{eq:upper_Koszul_1}
    \mathcal K^{M_s}(J(G)^s)
   =\mathop{*}_{k=1}^{m}
        \bigl\langle\{t_{k,1},t_{k,2}\},\{t_{k,3},t_{k,4}\}\bigr\rangle,
\end{equation}
where $\langle A,B\rangle$ denotes the simplicial complex with facets $A$ and $B$.

Let $f$ be a minimal generator of $J(G)^s$ dividing $M_s$. Write
\[
f = \frac{(\mathbf{x}^{V(G)})^s}{\mathbf{x}^{\mathbf{v}}}, \qquad \mathbf{x}^{\mathbf{v}} = \mathbf{x}^{F_1}\cdots \mathbf{x}^{F_s},
\]
where each $F_\ell$ is a maximal independent set of $G$. The condition $f \mid M_s$ is equivalent to $m_s \mid \mathbf{x}^{\mathbf{v}}$.

\smallskip
\noindent\textbf{Claim 1.} For each $B_i$, there exists a unique index $r_i$ such that $F_{r_i} \cap V(B_i) = W_i$ and $F_\ell \cap V(B_i) = U_i$ for all $\ell \neq r_i$.

\noindent\textit{Proof of Claim 1.} Let $1 \le j \le n_i$. By Theorem~\ref{thm:poset}(1), $\{u_{i,j}, w_{i,j}\}$ is an edge of $B_i$, so $|F_\ell \cap \{u_{i,j}, w_{i,j}\}| \le 1$ for every $\ell$, and hence $v(u_{i,j}) + v(w_{i,j}) \le s$. On the other hand, $m_s$ divides $\mathbf{x}^{\mathbf v}$, so $v(u_{i,j}) \ge \eta_s(u_{i,j}) = s-1$ and $v(w_{i,j}) \ge \eta_s(w_{i,j}) = 1$. Hence $s \le v(u_{i,j}) + v(w_{i,j}) \le s$, so equality must hold throughout. Thus, for every $u \in U_i$ and $w \in W_i$, we have $v(u) = s - 1$ and $v(w) = 1$. In particular, each $w \in W_i$ belongs to a unique set among $F_1, \ldots, F_s$. Define a map $\iota : V(B_i) \to \{1, \ldots, s\}$ as follows: for each $u \in U_i$, let $\iota(u)$ be the unique index $\ell$ such that $u \notin F_\ell$, and for each $w \in W_i$, let $\iota(w)$ be the unique index $k$ such that $w \in F_k$. For every edge $\{u,w\}\in E(B_i)$ with $u\in U_i$ and $w\in W_i$, we have $w\in F_{\iota(w)}$, so independence gives $u\notin F_{\iota(w)}$. By the definition of $\iota(u)$, this implies $\iota(u)=\iota(w)$. Because $B_i$ is connected, $\iota$ is a constant function. Therefore, Claim~1 follows.

\smallskip
\noindent\textbf{Claim 2.} For any choice of maximal independent sets $F_1, \ldots, F_s$ satisfying the conditions of Claim~1, we have
$$\mathbf{x}^{\mathbf v} / m_s = \prod_{k=1}^m p_k,$$
where $p_k = t_{k,1}t_{k,2}$ if $r_k = r_{k+1}$ and $p_k = t_{k,3}t_{k,4}$ if $r_k \neq r_{k+1}$.

\noindent\textit{Proof of Claim 2.} Put $T_k=\{t_{k,1},\ldots,t_{k,4}\}$. By Claim~1, each $F_\ell$ contains exactly one of $u_{k,\omega_k^R}$ and $w_{k,\omega_k^R}$, and exactly one of $u_{k+1,\omega_{k+1}^L}$ and $w_{k+1,\omega_{k+1}^L}$. We call these two vertices the \emph{selected endpoints} of $F_\ell$. By Construction~\ref{con1}, the vertices of $T_k$ are adjacent only to each other and to these four matching endpoints. Suppose first that $r_k=r_{k+1}$. At the index $\ell=r_k$, the selected endpoints of $F_\ell$ belong to $W_k$ and $W_{k+1}$, so the only vertex of $T_k$ that can belong to $F_\ell$ is $t_{k,2}$. At every other index, the selected endpoints belong to $U_k$ and $U_{k+1}$, so the only possible vertex is $t_{k,1}$. In each case, maximality of $F_\ell$ forces that vertex to occur. Thus $\prod_{\ell=1}^s \mathbf{x}^{F_\ell\cap T_k}=t_{k,1}^{s-1}t_{k,2}$.

Now suppose that $r_k\ne r_{k+1}$. At $\ell=r_k$, the selected endpoints belong to $W_k$ and $U_{k+1}$, forcing $t_{k,4}$. At $\ell=r_{k+1}$, they belong to $U_k$ and $W_{k+1}$, forcing $t_{k,3}$. At every other index they belong to $U_k$ and $U_{k+1}$, forcing $t_{k,1}$. Hence $\prod_{\ell=1}^s \mathbf{x}^{F_\ell\cap T_k}=t_{k,1}^{s-2}t_{k,3}t_{k,4}$. By Claim~1, the contribution from all blocks is $(\mathbf{x}^U)^{s-1}\mathbf{x}^W$. Dividing these products by $m_s=(\mathbf{x}^U)^{s-1}\mathbf{x}^W\prod_{k=1}^m t_{k,1}^{s-2}$ gives the stated formula.

\smallskip
\noindent\textbf{Claim 3.} For any choice of $p_i$ with $p_i = t_{i,1}t_{i,2}$ or $t_{i,3}t_{i,4}$, there exist maximal independent sets $F_1, \ldots, F_s$ satisfying Claim~1 such that $\mathbf{x}^{\mathbf v} / m_s = \prod_{i=1}^m p_i$.

\noindent\textit{Proof of Claim 3.} Since $s\ge2$, choose $r_1=1$ and define $r_{i+1}\in\{1,2\}$ successively by $r_{i+1}=r_i$ when $p_i=t_{i,1}t_{i,2}$ and $r_{i+1}=3-r_i$ when $p_i=t_{i,3}t_{i,4}$. For each $1\le\ell\le s$, choose all vertices of $W_i$ if $\ell=r_i$ and all vertices of $U_i$ otherwise, in every block $B_i$. At each connection, adjoin the unique vertex prescribed by the corresponding case in the proof of Claim~2, and call the resulting set $F_\ell$.

Each $F_\ell$ is independent: within a block its vertices lie in one part of the bipartition, and at each connection the chosen vertex is nonadjacent to the two selected endpoints of $F_\ell$. There are no edges between different sets $T_i$. Moreover, $|F_\ell|=n+m=\alpha(G)$ by Proposition~\ref{prop:chain-graph}, so $F_\ell$ is maximal independent. These sets satisfy Claim~1, and Claim~2 gives $\mathbf{x}^{\mathbf v}/m_s=\prod_{i=1}^m p_i$, as required. Since $G$ is unmixed, every minimal vertex cover of $G$ has $d$ elements, so $J(G)^s$ is generated in degree $sd$ and every product of $s$ cover monomials is a minimal generator of $J(G)^s$. In particular, $m_s\mid\mathbf{x}^{\mathbf v}$, so the corresponding product of cover monomials is a minimal generator $f$ of $J(G)^s$ dividing $M_s$.

A set $\sigma\subseteq V(G)$ belongs to $\mathcal K^{M_s}(J(G)^s)$ if and only if $\mathbf{x}^\sigma$ divides $M_s/f=\mathbf{x}^{\mathbf v}/m_s$ for some minimal generator $f$ dividing $M_s$. From Claims~2 and~3, Eq. \eqref{eq:upper_Koszul_1} follows. Each factor consists of two disjoint edges and is homotopy equivalent to $S^0$. Their join is homotopy equivalent to $S^{m-1}$. Hence Lemma~\ref{lem:koszul} gives
\[
 \beta_{m,M_s}(J(G)^s)=1.
\]
It follows that $\reg(J(G)^s)\ge\deg M_s-m=sd+m$, as required.
\end{proof}

\section{Arbitrarily large nonlinear power index for cover ideals}\label{sec_high_power}
We begin the proof of Theorem~\ref{thm_high_power} by determining the facets of $\Ind(H_r)$ and an ordering with linear quotients for $1\le s<r$. Throughout this section, set $S = \mathrm{k}[x_1,\ldots,x_{2r},a,b,c,d]$. Let $X = \{x_1,\ldots,x_{2r}\}$, $T = \{a,b,c,d\}$, and $V = X \cup T$. We use the notation of Section~\ref{subsec:notation} for this vertex set $V$. Set
\begin{align*}
    &Q_i = \{x_i,x_{i+1},a\} \quad (1 \le i \le 2r-3), \qquad Q_{2r-2} = \{x_{2r-2},x_{2r-1},b\},\\
    &Q_{2r-1}=\{x_{2r-1},x_{2r},c\}, \quad Q_{2r}=\{x_{2r},x_1,d\},\\
    &E_1 = \{x_1,a,d\},\quad E_2 = \{x_{2r-2},a,b\},\quad E_3 = \{x_{2r-1},b,c\},\quad E_4 = \{x_{2r},c,d\},\\
    &T_0 = \{a,b,c\}, \quad T_1 = \{a,c,d\}.
\end{align*}

\begin{lemma}\label{lem_ind_H}
The graph $H_r$ from Construction~\ref{con2} is connected and unmixed with $\alpha(H_r) = 3$ and $\omega(H_r) = 2r+1$. Moreover, the facets of $\Ind(H_r)$ are $Q_1,\dots, Q_{2r}, E_1,E_2,E_3,E_4,T_0,T_1$.
\end{lemma}

\begin{proof}
In $H_r$, we have
\[
N_{H_r}(c) = \{x_1,\ldots,x_{2r-2}\}, \quad N_{H_r}(a) = \{x_{2r-1},x_{2r}\}, \quad N_{H_r}(d) = \{b,x_2,\ldots,x_{2r-1}\}.
\]
Thus, the vertices $c,x_2,d,x_{2r-1},a$ form a path in $H_r$ whose vertex set $L$ satisfies $N_{H_r}[L] = V(H_r)$. Hence, $H_r$ is connected.

The facets of the independence complex of $H_r$ are the maximal cliques of $G_r$. Since $G_r[X]$ is a $2r$-cycle, every clique of $G_r$ contains at most $2$ vertices of $X$.
\begin{enumerate}
    \item The endpoints of each edge of this cycle have a unique common neighbor in $T$. Hence the maximal cliques of $G_r$ meeting $X$ in $2$ vertices are exactly $Q_i$ for $1\leq i\leq 2r$.
    \item We have
    \[
    N_{G_r}(x_i) \cap T =
    \begin{cases}
        \{a,d\} & \text{if } i = 1, \\
        \{a\} & \text{if } 2 \le i \le 2r-3, \\
        \{a,b\} & \text{if } i = 2r-2, \\
        \{b,c\} & \text{if } i = 2r-1, \\
        \{c,d\} & \text{if } i = 2r.
    \end{cases}
    \]
    Hence, the maximal cliques of $G_r$ containing one vertex of $X$ are exactly $E_1,E_2,E_3,E_4$.
    \item Inside $T$, the maximal cliques of $G_r$ are exactly $T_0$ and $T_1$.
\end{enumerate}
Therefore, the independence complex of $H_r$ is pure of dimension $2$ with $2r+6$ facets 
\[
 Q_1,\ldots,Q_{2r}, E_1,E_2,E_3,E_4, T_0,T_1.
\] 
Consequently, $H_r$ is unmixed, $\alpha(H_r) = 3$, and $\omega(H_r) = (2r+4) - 3 = 2r+1$.
\end{proof}

Since the maximal independent sets of $H_r$ are the complements of its minimal vertex covers, the minimal generators of $J(H_r)$ are given by $\mathbf{x}^V / \mathbf{x}^W$, where $W$ ranges over the facets of $\Ind(H_r)$. Let $\Omega_1(H_r)$ be the set of indicator vectors of the facets of $\Ind(H_r)$, and let $\Omega_s(H_r) = \Omega_1(H_r) + \cdots + \Omega_1(H_r)$ be the $s$-fold Minkowski sum, namely, the set of vectors that can be expressed as a sum of $s$ elements of $\Omega_1(H_r)$.

We now establish the uniqueness of a normalized representation for elements $\mathbf{w} \in \Omega_s(H_r)$ and use it to prove that $J(H_r)^s$ has linear quotients when $s \le r-1$.

\begin{lemma}\label{lem:unique_rep}
Let $\mathbf{w} \in \Omega_s(H_r)$. Then $\mathbf{w}$ admits a unique representation
\[
\mathbf{w} = \mu_{Q_1} \mathbf{1}_{Q_1} + \cdots + \mu_{Q_{2r}} \mathbf{1}_{Q_{2r}} + \mu_{E_1} \mathbf{1}_{E_1} + \cdots + \mu_{E_4} \mathbf{1}_{E_4} + \mu_{T_0} \mathbf{1}_{T_0} + \mu_{T_1} \mathbf{1}_{T_1}
\]
with $\mu_{Q_i}, \mu_{E_j}, \mu_{T_k} \in \NN$ satisfying $\min(\mu_{E_2},\mu_{E_3}) = 0$ and $\min(\mu_{E_1},\mu_{E_4}) = 0$.
\end{lemma}

\begin{proof}
Let $\RR^{2r+6}$ be a $(2r+6)$-dimensional vector space with standard basis vectors $\varepsilon_F$, where $F$ ranges over the $2r+6$ facets of $\Ind(H_r)$. Let $\Phi \colon \RR^{2r+6} \to \RR^V$ be the linear map sending the standard basis vectors of $\RR^{2r+6}$ to the $2r+6$ facet indicator vectors
\[
\mathbf{1}_{Q_1}, \ldots, \mathbf{1}_{Q_{2r}}, \mathbf{1}_{E_1}, \ldots, \mathbf{1}_{E_4}, \mathbf{1}_{T_0}, \mathbf{1}_{T_1}.
\]
Observe that
\begin{align*}
\mathbf{1}_{Q_{2r-1}} - (\mathbf{1}_{E_3} - \mathbf{1}_{T_0}) - (\mathbf{1}_{E_4} - \mathbf{1}_{T_1}) &= 2\mathbf{e}_a + \mathbf{e}_c, \\
\sum_{i=1}^{2r-3} (-1)^{i-1} \mathbf{1}_{Q_i} - (\mathbf{1}_{E_1} - \mathbf{1}_{T_1}) - (\mathbf{1}_{E_2} - \mathbf{1}_{T_0}) &= \mathbf{e}_a + 2\mathbf{e}_c.
\end{align*}
Hence, $\mathbf{e}_a, \mathbf{e}_c \in \operatorname{Im}(\Phi)$. Therefore,
\begin{align*}
\mathbf{e}_b &= \mathbf{1}_{T_0} - \mathbf{e}_a - \mathbf{e}_c, & \mathbf{e}_d &= \mathbf{1}_{T_1} - \mathbf{e}_a - \mathbf{e}_c, \\
\mathbf{e}_{x_1} &= \mathbf{1}_{E_1} - \mathbf{e}_a - \mathbf{e}_d, & \mathbf{e}_{x_{2r-1}} &= \mathbf{1}_{E_3} - \mathbf{e}_b - \mathbf{e}_c, \\
\mathbf{e}_{x_{2r}} &= \mathbf{1}_{E_4} - \mathbf{e}_c - \mathbf{e}_d
\end{align*}
all lie in $\operatorname{Im}(\Phi)$. Finally, $\mathbf{e}_{x_i} = \mathbf{1}_{Q_{i-1}} - \mathbf{e}_{x_{i-1}} - \mathbf{e}_a \in \operatorname{Im}(\Phi)$ for $i = 2, \ldots, 2r-2$. Thus, $\Phi$ is surjective and $\dim_{\RR} \ker \Phi = 2$. The vectors
\begin{align*}
\mathbf{v}_1 &= \varepsilon_{E_2} + \varepsilon_{E_3} - \varepsilon_{Q_{2r-2}} - \varepsilon_{T_0}, \\
\mathbf{v}_2 &= \varepsilon_{E_1} + \varepsilon_{E_4} - \varepsilon_{Q_{2r}} - \varepsilon_{T_1}
\end{align*}
belong to $\ker \Phi$ and have disjoint supports; hence, they form a basis of $\ker \Phi$.

Starting with any facet decomposition, replace a pair of summands $\mathbf{1}_{E_2} + \mathbf{1}_{E_3}$ with $\mathbf{1}_{Q_{2r-2}} + \mathbf{1}_{T_0}$ as long as both $E_2$ and $E_3$ occur. Similarly, replace $\mathbf{1}_{E_1} + \mathbf{1}_{E_4}$ with $\mathbf{1}_{Q_{2r}} + \mathbf{1}_{T_1}$ whenever both $E_1$ and $E_4$ occur. These replacements preserve $\mathbf{w}$ and the total number of summands. The second replacement does not change the multiplicities of $E_2$ and $E_3$, so the resulting multiplicities satisfy both minimum conditions. If two such normalized decompositions represent $\mathbf{w}$, their difference in $\ker \Phi$ is $\lambda_1 \mathbf{v}_1 + \lambda_2 \mathbf{v}_2$ for some $\lambda_1, \lambda_2 \in \RR$. Both the $E_2$ and $E_3$ coordinates change by $\lambda_1$, so their minimum changes by $\lambda_1$. Since both minima are zero, $\lambda_1 = 0$. Comparing the $E_1$ and $E_4$ minima gives $\lambda_2 = 0$ as well.
\end{proof}

Put $M = \mathbf{x}^V$. For $\mathbf{w} \in \NN^V$, let $\mathbf{w}_X$ be its restriction to $X$ and $|\mathbf{w}|_X = \sum_{j=1}^{2r} w(x_j)$. For $\mathbf{w} \in \Omega_s(H_r)$, set $u_{\mathbf{w}} = M^s / \mathbf{x}^{\mathbf{w}}$. The distinct monomials $u_{\mathbf{w}}$ are the minimal generators of $J(H_r)^s$, all of degree $s(2r+1)$. We order $\Omega_s(H_r)$ first by $|\mathbf{w}|_X$ and then lexicographically, using the coordinate sequence $x_1, \ldots, x_{2r}, a, b, c, d$. Thus,
\[
 \mathbf w'<\mathbf w \quad\Longleftrightarrow\quad
 |\mathbf w'|_X<|\mathbf w|_X\quad\text{or}\quad
 \bigl(|\mathbf w'|_X=|\mathbf w|_X\ \text{and}\ \mathbf w'<_{\mathrm{lex}}\mathbf w\bigr).
\]
Let $I(\mathbf w)=(u_{\mathbf w'}\mid\mathbf w'<\mathbf w)$. We describe its colon by $u_{\mathbf w}$ in terms of the normalized multiplicities $\mu_{Q_i},\mu_{E_j},\mu_{T_k}$ of Lemma~\ref{lem:unique_rep}.

Define a set $S(\mathbf{w}) \subseteq X$ as follows. Among $x_1, x_{2r-1}, x_{2r}$, include each vertex $x_j$ for which $w(x_j) > 0$. For $2 \le k \le 2r-2$, include $x_k$ if at least one of the following conditions holds:
\begin{enumerate}[label=\textup{(\roman*)}]
\item $\mu_{Q_k} > 0$;
\item $k = 2r-2$ and $\mu_{E_2} > 0$;
\item $k$ is even and $\mu_{Q_i} > 0$ for every odd $i$ with $1 \le i \le k-1$;
\item $k$ is odd, $\mu_{E_1} + \mu_{Q_{2r}} > 0$, and $\mu_{Q_i} > 0$ for every even $i$ with $2 \le i \le k-1$.
\end{enumerate}
Let $L(\mathbf{w})$ be the ideal generated by $S(\mathbf{w})$ together with $a$ if $\mu_{Q_{2r-1}} > 0$ and $\mu_{T_0} + \mu_{T_1} + \mu_{E_1} + \mu_{E_2} > 0$, and with $b$ if $\mu_{T_0} > 0$.

\begin{lemma}\label{lem_colon_1}
For every $\mathbf{w} \in \Omega_s(H_r)$, we have $L(\mathbf{w}) \subseteq I(\mathbf{w}) : u_{\mathbf{w}}$.
\end{lemma}
\begin{proof}
For each generator $y$ of $L(\mathbf{w})$, we construct a vector $\mathbf{v} = \mathbf{w} - \mathbf{e}_y + \mathbf{e}_z$ with $\mathbf{v} \in \Omega_s(H_r)$ and $\mathbf{v} < \mathbf{w}$ by replacing a sum of facets in a decomposition of $\mathbf{w}$ with another sum of facets, where each facet stands for its indicator vector. This suffices since $u_{\mathbf{v}} / \gcd(u_{\mathbf{v}}, u_{\mathbf{w}}) = y$.

\begin{enumerate}
    \item Suppose $y=x_1$. Since $w(x_1)=\mu_{Q_1}+\mu_{Q_{2r}}+\mu_{E_1}>0$, at least one of $Q_1,Q_{2r},E_1$ occurs. If $Q_1$ occurs, use $Q_1\to Q_2$ for $r>2$ and $Q_1\to E_2$ for $r=2$. Otherwise use $Q_{2r}\to E_4$ or $E_1\to T_1$, according to which facet occurs.    
    \item Suppose $y=x_{2r-1}$. Since $w(x_{2r-1})=\mu_{Q_{2r-2}}+\mu_{Q_{2r-1}}+\mu_{E_3}>0$, at least one of the moves $Q_{2r-2}\to E_2$, $Q_{2r-1}\to E_4$, or $E_3\to T_0$ is available.
    \item Suppose $y = x_{2r}$. Since $w(x_{2r}) = \mu_{Q_{2r-1}} + \mu_{Q_{2r}} + \mu_{E_4} > 0$, we use one of the moves $Q_{2r-1} \to E_3$, $Q_{2r} \to E_1$, or $E_4 \to T_1$.
    \item Suppose $y=x_k$ with $2\le k\le 2r-2$ and $\mu_{Q_k}>0$, so that $Q_k$ occurs.
    \begin{itemize}
        \item If $2\le k\le 2r-4$, use $Q_k\to Q_{k+1}$, which replaces $x_k$ with $x_{k+2}$.
        \item If $k=2r-3$ (so $r\ge3$), use $Q_{2r-3}\to E_2$, which replaces $x_{2r-3}$ with $b$.
        \item If $k=2r-2$, use $Q_{2r-2}\to E_3$, which replaces $x_{2r-2}$ with $c$.
    \end{itemize}
    \item Suppose $y = x_{2r-2}$ with $\mu_{E_2} > 0$. We use the move $E_2 \to T_0$.
    \item Suppose $y=x_k$ with $k=2\ell$, $1\le\ell<r$ and $\mu_{Q_i} > 0$ for every odd $i$ with $i < 2\ell$. The move
    \[
       \sum_{j=1}^{\ell} Q_{2j-1}\ \longrightarrow\ E_1+\sum_{j=1}^{\ell-1}Q_{2j}
    \]
    replaces $x_k$ with $d$ (when $k = 2$, the right-hand side consists only of $E_1$).
    \item Suppose $y=x_k$ with $k=2\ell+1$, $1\le\ell<r-1$, $\mu_{E_1}+\mu_{Q_{2r}}>0$, and $\mu_{Q_i}>0$ for every even $i$ with $2\le i\le 2\ell$. Replace $\sum_{j=1}^{\ell}Q_{2j}$ by $\sum_{j=1}^{\ell}Q_{2j-1}$. This replaces $x_k$ by $x_1$. Simultaneously use $E_1\to T_1$ or $Q_{2r}\to E_4$, according to which facet occurs. Either move replaces $x_1$ by $c$, so the net change is $-\mathbf e_{x_k}+\mathbf e_c$.
\end{enumerate}

Each exchange either decreases $|\mathbf w|_X$ or preserves it and replaces an $X$-variable by one of higher index. In both cases the resulting vector precedes $\mathbf w$.

If $y=a$, then $Q_{2r-1}$ occurs together with at least one of $T_0,T_1,E_1,E_2$. We use the corresponding exchange below.
\begin{align*}
Q_{2r-1} + T_j &\ \longrightarrow\ E_3 + E_4 \quad (j = 0, 1), \\
Q_{2r-1} + E_1 &\ \longrightarrow\ E_3 + Q_{2r}, \qquad
Q_{2r-1} + E_2 \ \longrightarrow\ Q_{2r-2} + E_4.
\end{align*}
Each preserves the $X$-coordinates and replaces $a$ with $b$ or $d$. Finally, if $y = b$, replacing $T_0$ with $T_1$ replaces $b$ with $d$ and preserves all $X$-coordinates. These exchanges also yield earlier vectors.
\end{proof}

For the reverse inclusion we consider an earlier vector $\mathbf w'$. We write $\mu'_{Q_i},\mu'_{E_j},\mu'_{T_k}$ for its normalized multiplicities and $\mathbf w_X$ for the restriction of $\mathbf w$ to $X$.

\begin{lemma}\label{lem_colon_2}
Let $\mathbf{w}, \mathbf{w}' \in \Omega_s(H_r)$. If $\mathbf{w}'_X <_{\mathrm{lex}} \mathbf{w}_X$, then $w'(x_k) < w(x_k)$ for some $x_k \in S(\mathbf{w})$.
\end{lemma}
\begin{proof}
Let $k$ be the first index at which the $X$-coordinates differ. Then $w'(x_k) < w(x_k)$. If $k \in \{1, 2r-1, 2r\}$, then $w(x_k) > 0$, so by definition $x_k \in S(\mathbf{w})$. For $2 \le k \le 2r-2$, we may assume $\mu_{Q_k} = 0$, and also $\mu_{E_2} = 0$ when $k = 2r-2$, since otherwise $x_k \in S(\mathbf{w})$ by definition.

Put $\delta_i = \mu'_{Q_i} - \mu_{Q_i}$. For $k < 2r-2$, we have $w(x_k) = \mu_{Q_{k-1}} + \mu_{Q_k}$, whereas $w(x_{2r-2}) = \mu_{Q_{2r-3}} + \mu_{Q_{2r-2}} + \mu_{E_2}$. In either case, under the assumption above that $\mu_{Q_k} = 0$ (and $\mu_{E_2} = 0$ when $k = 2r-2$), we have $w(x_k) = \mu_{Q_{k-1}}$. Hence,
\[
\mu'_{Q_{k-1}} \le w'(x_k) < w(x_k) = \mu_{Q_{k-1}}.
\]
Therefore, $\delta_{k-1} < 0$. For every $j$ such that $2 \le j < k$, we have $w'(x_j) = w(x_j)$, and hence $\delta_{j-1} + \delta_j = 0$, so $\mu_{Q_{k-1}}, \mu_{Q_{k-3}}, \ldots$ are positive. If $k$ is even, condition~\textup{(iii)} applies, which implies that $x_k \in S(\mathbf{w})$. If $k$ is odd, then $\delta_1 > 0$. Since $w'(x_1) = w(x_1)$, we obtain
\[
\mu_{Q_{2r}} + \mu_{E_1} - (\mu'_{Q_{2r}} + \mu'_{E_1}) = \delta_1 > 0.
\]
Hence, $\mu_{E_1} + \mu_{Q_{2r}} > 0$, so condition~\textup{(iv)} applies and implies that $x_k \in S(\mathbf{w})$.
\end{proof}

\begin{lemma}\label{lem:equal-coordinates}
Let $1 \le s < r$ and $\mathbf{w}, \mathbf{w}' \in \Omega_s(H_r)$ with $\mathbf{w}'_X = \mathbf{w}_X$ and $\mathbf{w}' <_{\mathrm{lex}} \mathbf{w}$. Then $w'(y) < w(y)$ for some $y \in \{a,b\}$ that is a generator of $L(\mathbf{w})$.
\end{lemma}
\begin{proof}
Since $\mathbf w'_X=\mathbf w_X$ and $\mathbf w'<_{\mathrm{lex}}\mathbf w$, the first of the coordinates $a,b,c,d$ at which $\mathbf w'$ and $\mathbf w$ differ is smaller for $\mathbf w'$. After a preliminary Step~1, Steps~2 and~3 treat the cases in which this coordinate is $a$ or $b$, and Step~4 shows that it cannot be $c$ or $d$. For ease of reading, we divide the proof into these steps.

\medskip
\noindent\textbf{Step 1.} We prove that $\mu_{Q_i}=\mu'_{Q_i}$ for $1\le i\le 2r-3$. Put $\delta_i=\mu'_{Q_i}-\mu_{Q_i}$. Equality at $x_2,\ldots,x_{2r-3}$ gives $\delta_{i+1}=-\delta_i$ for $1\le i\le 2r-4$. Suppose $\delta_1\ne0$. By interchanging the two decompositions for this step, we may assume $\delta_1>0$. Every one of the $r-1$ odd-indexed facets $Q_1,Q_3,\ldots,Q_{2r-3}$ then occurs in $\mathbf w'$. Since $s\le r-1$, we have $s=r-1$ and
\[
       \mathbf w'=\sum_{j=1}^{r-1}\mathbf 1_{Q_{2j-1}}.
\]
Thus both vectors have $X$-coordinates equal to one on $x_1,\ldots,x_{2r-2}$ and zero on $x_{2r-1},x_{2r}$. These coordinates sum to $2s$, so each facet in the decomposition of $\mathbf w$ contains two vertices of $X$. The corresponding edges form a perfect matching of the path induced by $x_1,\ldots,x_{2r-2}$. Its left endpoint forces the first edge, and successive removal of the forced pairs gives the unique matching with odd edge indices. Each such edge determines its facet. This contradicts $\delta_1>0$. The argument also covers $r=2$, when the path consists of a single edge.

\medskip
\noindent\textbf{Step 2.} We show that if $w'(a) < w(a)$, then $a \in L(\mathbf{w})$. Let $q=\sum_{i=1}^{2r-3} \mu_{Q_i}=\sum_{i=1}^{2r-3} \mu'_{Q_i}$, where the equality follows from Step~1. The facets not containing $a$ are $Q_{2r-2}, Q_{2r-1}, Q_{2r}, E_3, E_4$. Hence,
\[
s - w(a) = \mu_{Q_{2r-2}} + \mu_{Q_{2r-1}} + \mu_{Q_{2r}} + \mu_{E_3} + \mu_{E_4}.
\]
Furthermore, we have
\begin{equation}\label{eq:a}
w(x_{2r-1}) + w(x_{2r}) = \mu_{Q_{2r-2}} + \mu_{Q_{2r-1}} + \mu_{E_3} + (\mu_{Q_{2r-1}} + \mu_{Q_{2r}} + \mu_{E_4}) = s - w(a) + \mu_{Q_{2r-1}}.
\end{equation}
Since $\mathbf{w}'_X = \mathbf{w}_X$, we have $s - w(a) + \mu_{Q_{2r-1}} = s - w'(a) + \mu'_{Q_{2r-1}}$. Hence, if $w'(a) < w(a)$, then $\mu'_{Q_{2r-1}} < \mu_{Q_{2r-1}}$. In particular, $\mu_{Q_{2r-1}} > 0$. Also, $w(a)=q+\mu_{T_0}+\mu_{T_1}+\mu_{E_1}+\mu_{E_2}$ and $w(a)>w'(a)\ge q$, so $\mu_{T_0}+\mu_{T_1}+\mu_{E_1}+\mu_{E_2}>0$. Therefore, $a \in L(\mathbf{w})$ by definition.

\medskip
\noindent\textbf{Step 3.} We show that if $w'(a) = w(a)$ and $w'(b) < w(b)$, then $b \in L(\mathbf{w})$. By~\eqref{eq:a}, we have $\mu_{Q_{2r-1}} = \mu'_{Q_{2r-1}}$. Assume for contradiction that $\mu_{T_0} = 0$. We have
\[
w(x_{2r-1}) = \mu_{Q_{2r-2}} + \mu_{Q_{2r-1}} + \mu_{E_3} \qquad \text{and} \qquad w(b) = \mu_{Q_{2r-2}} + \mu_{E_2} + \mu_{E_3} + \mu_{T_0}.
\]
Hence, $w(b) = w(x_{2r-1}) - \mu_{Q_{2r-1}} + \mu_{E_2} + \mu_{T_0}$. Since $w(x_{2r-1}) = w'(x_{2r-1})$ and $\mu_{Q_{2r-1}} = \mu'_{Q_{2r-1}}$, we deduce that $w(b) - w'(b) = \mu_{E_2} - (\mu'_{E_2} + \mu'_{T_0}) > 0$. Thus $\mu_{E_2} > \mu'_{E_2} \ge 0$. Because the representation is normalized, $\min(\mu_{E_2}, \mu_{E_3}) = 0$, which implies $\mu_{E_3} = 0$. Then,
\[
\mu_{Q_{2r-2}} = w(x_{2r-1}) - \mu_{Q_{2r-1}} - \mu_{E_3} = w(x_{2r-1}) - \mu_{Q_{2r-1}} \ge w'(x_{2r-1}) - \mu'_{Q_{2r-1}} - \mu'_{E_3} = \mu'_{Q_{2r-2}}.
\]
This implies that
\[
w(x_{2r-2}) = \mu_{Q_{2r-3}} + \mu_{Q_{2r-2}} + \mu_{E_2} > \mu'_{Q_{2r-3}} + \mu'_{Q_{2r-2}} + \mu'_{E_2} = w'(x_{2r-2}),
\]
a contradiction. Hence $\mu_{T_0} > 0$, so $b \in L(\mathbf{w})$ by definition.

\medskip
\noindent\textbf{Step 4.} Finally, suppose that $w'(a)=w(a)$ and $w'(b)=w(b)$. The facets omitting $c$ give
\begin{align*}
 s-w(c)&=q+\mu_{Q_{2r-2}}+\mu_{Q_{2r}}+\mu_{E_1}+\mu_{E_2}\\
       &=q+w(x_1)+w(x_{2r-2})-\mu_{Q_1}-\mu_{Q_{2r-3}}.
\end{align*}
The second line uses $w(x_1)=\mu_{Q_1}+\mu_{Q_{2r}}+\mu_{E_1}$ and $w(x_{2r-2})=\mu_{Q_{2r-3}}+\mu_{Q_{2r-2}}+\mu_{E_2}$. It remains valid when $r=2$, since $Q_1$ then meets both endpoints. By Step~1 the right-hand side is the same for $\mathbf w'$. Thus $w'(c)=w(c)$, and the common total degree $3s$ forces $w'(d)=w(d)$. This contradicts $\mathbf w'<_{\mathrm{lex}}\mathbf w$.
\end{proof}

\begin{lemma}\label{lem:smaller-x-weight}
If $\mathbf{w}, \mathbf{w}' \in \Omega_s(H_r)$ and $|\mathbf{w}'|_X < |\mathbf{w}|_X$, then $w'(x_k) < w(x_k)$ for some $x_k \in S(\mathbf{w})$.
\end{lemma}
\begin{proof}
Note that $|\mathbf{w}|_X = \sum_{F \in \mathcal{F}} |F \cap X| \mu_F$, where $\mathcal{F}$ is the set of facets of $\Ind(H_r)$ and $\mu_F$ is the multiplicity of $F$ in the decomposition of $\mathbf{w}$. Hence, it is enough to prove that the multiplicities in the decomposition of $\mathbf{w}$ solve the minimization problem
\[
\min \sum_{F \in \mathcal{F}} |F \cap X| y_F
\]
in the variables $y_F$, subject to $y_F \ge 0$ and $\sum_{F \ni x_i} y_F \ge w(x_i)$ for all $x_i \in S(\mathbf{w})$. Let $D = \{k : w(x_k) > 0,\ x_k \notin S(\mathbf{w})\}$. Every $k \in D$ lies in $\{2, \ldots, 2r-2\}$ and satisfies $\mu_{Q_k} = 0$; if $k = 2r-2$, then also $\mu_{E_2} = 0$. Since $w(x_k)=\mu_{Q_{k-1}}$ under these conditions, we have $\mu_{Q_{k-1}}>0$. By Farkas's lemma~\cite{Sch}, it suffices to show that there exists a certificate $\boldsymbol{\lambda} \in \RR^{2r}_{\ge 0}$ satisfying the following three conditions:
\begin{enumerate}
    \item[(P1)] $\lambda_k = 0$ for all $k \in D$;
    \item[(P2)] $\sum_{x_i \in F \cap X} \lambda_i \le |F \cap X|$ for every $F \in \mathcal{F}$;
    \item[(P3)] $\sum_{x_i \in F \cap X} \lambda_i = |F \cap X|$ whenever $F$ appears in the normalized decomposition of $\mathbf{w}$ (that is, $\mu_F > 0$).
\end{enumerate}
Indeed, suppose such a certificate exists, and assume that $w'(x_i) \ge w(x_i)$ for all $x_i \in S(\mathbf{w})$. Then $\lambda_i w'(x_i) \ge \lambda_i w(x_i)$ for every $i$. Write $\mathbf{w}' = \sum_{\ell=1}^s \mathbf{1}_{F'_\ell}$, where the facets $F'_\ell$ may coincide (counted with multiplicity). Then
\begin{align*}
|\mathbf{w}'|_X &= \sum_{\ell=1}^s |F'_\ell \cap X| \ge \sum_{\ell=1}^s \sum_{x_i \in F'_\ell \cap X} \lambda_i = \sum_i \lambda_i w'(x_i) \\
&\ge \sum_i \lambda_i w(x_i) = \sum_{m=1}^s \sum_{x_i \in F_m \cap X} \lambda_i = \sum_{m=1}^s |F_m \cap X| = |\mathbf{w}|_X,
\end{align*}
where $\mathbf{w} = \sum_{m=1}^s \mathbf{1}_{F_m}$.

Define $U, Z \subseteq \{1, \ldots, 2r-2\}$ by descending recursion. Set $2r-2 \notin U$ and put $2r-2 \in Z$ exactly when $2r-2 \in D$. For $i = 2r-3, \ldots, 1$, set
\[
\begin{aligned}
 i \in U &\quad\Longleftrightarrow\quad i+1 \in Z \ \text{and}\ \mu_{Q_i} > 0, \\
 i \in Z &\quad\Longleftrightarrow\quad i \in D \ \text{or}\ i+1 \in U.
\end{aligned}
\]
These sets are disjoint. Indeed, assume inductively that $i+1$ does not belong to both sets. If $i \in U$, then $\mu_{Q_i} > 0$ excludes $i \in D$, and $i+1 \in Z$ excludes $i+1 \in U$; thus $i \notin Z$. Define
\[
 \lambda_i = \begin{cases}
 2 & \text{if } i \in U, \\
 0 & \text{if } i \in Z, \\
 1 & \text{otherwise.}
 \end{cases}
\]
In particular, $\lambda_{2r-1} = \lambda_{2r} = 1$. Since $D \subseteq Z$, property~\textup{(P1)} holds.

\smallskip
\noindent\textbf{Claim 1.} We have $1 \notin U$. Suppose for contradiction that $1 \in U$. Then $\mu_{Q_1} > 0$ and $2 \in Z$. For each even index $2j \in Z$, if $2j \notin D$, then $2j+1 \in U$, and hence $\mu_{Q_{2j+1}} > 0$ and $2j+2 \in Z$. Since $2r-2 \notin U$, having $2r-2 \in Z$ implies $2r-2 \in D$. This process must terminate at some even $2m \in D$ with $\mu_{Q_1},\mu_{Q_3},\ldots,\mu_{Q_{2m-1}}>0$. By condition~\textup{(iii)}, however, this implies that $x_{2m} \in S(\mathbf{w})$, a contradiction. Hence $1 \notin U$.

\smallskip
\noindent\textbf{Claim 2.} If $1 \in Z$, then $\mu_{E_1} = \mu_{Q_{2r}} = 0$. Suppose that $1 \in Z$. Since $1 \notin D$, this implies that $2 \in U$. If $r=2$, this contradicts $2r-2\notin U$. If $r>2$, we have $\mu_{Q_2}>0$ and $3\in Z$. Inductively, at each odd index $2j+1 \in Z$, either $2j+1 \in D$ and the chain terminates, or $2j+1 \notin D$, forcing $2j+2 \in U$, $\mu_{Q_{2j+2}} > 0$, and $2j+3 \in Z$. Since $2r-2 \notin U$, reaching $2r-3 \in Z$ forces $2r-3 \in D$. Thus the process terminates at some odd $2m+1 \in D$ with $\mu_{Q_2}, \mu_{Q_4}, \ldots, \mu_{Q_{2m}} > 0$. By condition~\textup{(iv)}, we must have $\mu_{E_1} + \mu_{Q_{2r}} = 0$. Hence, $\mu_{E_1} = \mu_{Q_{2r}} = 0$.

We now verify \textup{(P2)} and \textup{(P3)} for each facet of $\Ind(H_r)$.
\begin{enumerate}
    \item For $T_0$ and $T_1$, since $|T_0 \cap X| = |T_1 \cap X| = 0$, the conditions hold immediately.
    \item For $E_3$, $E_4$, and $Q_{2r-1}$, their intersections with $X$ are contained in $\{x_{2r-1}, x_{2r}\}$. Since $\lambda_{2r-1} = \lambda_{2r} = 1$, both \textup{(P2)} and \textup{(P3)} follow.
    \item For $E_1$ and $Q_{2r}$, since $\lambda_1 \le 1$ and $\lambda_{2r} = 1$, \textup{(P2)} holds. If $E_1$ or $Q_{2r}$ appears in the normalized decomposition of $\mathbf{w}$—that is, $\mu_{E_1} + \mu_{Q_{2r}} > 0$—then Claim~2 implies that $1 \notin Z$, and hence $\lambda_1 = 1$. Thus \textup{(P3)} holds.
    \item For $E_2$ and $Q_{2r-2}$, since $\lambda_{2r-2} \le 1$ and $\lambda_{2r-1} = 1$, \textup{(P2)} holds. If $E_2$ or $Q_{2r-2}$ is used in the normalized decomposition of $\mathbf{w}$—that is, $\mu_{E_2} + \mu_{Q_{2r-2}} > 0$—then $2r-2 \notin D$, so $2r-2 \notin Z$. Hence $\lambda_{2r-2} = 1$, and \textup{(P3)} holds.
    \item For $Q_i$ with $1 \le i \le 2r-3$, we have $|Q_i \cap X| = 2$. If $i\in U$, then $i+1\in Z$, and if $i+1\in U$, then $i\in Z$. Thus $\lambda_i+\lambda_{i+1}\le2$, proving \textup{(P2)}. If $\mu_{Q_i}>0$ and $i+1\in Z$, then $i\in U$. If $\mu_{Q_i}>0$ and $i\in Z$, then $i\notin D$, so $i+1\in U$. Consequently the weights on a used $Q_i$ are $(2,0)$, $(0,2)$ or $(1,1)$, proving \textup{(P3)}. \qedhere
\end{enumerate}
\end{proof}

\begin{proposition}\label{prop:threshold-low}
If $1\le s<r$, then $I(\mathbf w):u_{\mathbf w}=L(\mathbf w)$ for every $\mathbf w\in\Omega_s(H_r)$. In particular, $J(H_r)^s$ has linear quotients in the order specified above.
\end{proposition}
\begin{proof}
Lemma~\ref{lem_colon_1} gives the inclusion $L(\mathbf w)\subseteq I(\mathbf w):u_{\mathbf w}$. For the reverse inclusion, consider a generator $u_{\mathbf w'}/\gcd(u_{\mathbf w'},u_{\mathbf w})$ of the colon ideal, where $\mathbf w'<\mathbf w$. If $|\mathbf w'|_X<|\mathbf w|_X$, apply Lemma~\ref{lem:smaller-x-weight}. If $|\mathbf w'|_X=|\mathbf w|_X$ but $\mathbf w'_X\ne\mathbf w_X$, then $\mathbf w'_X<_{\mathrm{lex}}\mathbf w_X$ by the definition of the order, so apply Lemma~\ref{lem_colon_2}. If the $X$-coordinates agree, apply Lemma~\ref{lem:equal-coordinates}. In each case we obtain a variable $y\in L(\mathbf w)$ with $w'(y)<w(y)$. Thus $y$ divides $u_{\mathbf w'}/\gcd(u_{\mathbf w'},u_{\mathbf w})$, so this quotient belongs to $L(\mathbf w)$. This proves the reverse inclusion.
\end{proof}

The bound $s<r$ entered in Step~1 of Lemma~\ref{lem:equal-coordinates}. At $s=r$, the two alternating perfect matchings on the cycle give distinct facet sums with the same $X$-coordinates. Adding $s-r$ copies of $Q_1$ to each sum gives the obstruction for every $s\ge r$.

\begin{proposition}\label{prop:nonlinear-presentation}
For every $s \ge r \ge 2$, the ideal $J(H_r)^s$ is not linearly presented.
\end{proposition}

\begin{proof}
Set
\[
 \boldsymbol\eta=(s-r+1)(\mathbf e_{x_1}+\mathbf e_{x_2})
       +\sum_{j=3}^{2r}\mathbf e_{x_j}+(s-2)\mathbf e_a,
 \qquad M_{\boldsymbol\eta}=\frac{M^s}{\mathbf x^{\boldsymbol\eta}}.
\]
Every coordinate of $\boldsymbol\eta$ lies between $0$ and $s$. Since $|\boldsymbol\eta|=3s-2$, we have $\deg M_{\boldsymbol\eta}=s(2r+1)+2$. To determine $\mathcal K^{M_{\boldsymbol\eta}}(J(H_r)^s)$, we first identify the minimal generators of $J(H_r)^s$ that divide $M_{\boldsymbol\eta}$. Let $f=\prod_{i=1}^s(M/\mathbf{x}^{W_i})$ be a minimal generator, where each $W_i$ is a facet of $\Ind(H_r)$. Write $\mathbf v=\sum_{i=1}^s\mathbf1_{W_i}$. Comparing exponents gives
\[
 f\mid M_{\boldsymbol\eta}
 \quad\Longleftrightarrow\quad
 s-v(y)\le s-\eta(y)\ \text{for all }y\in V
 \quad\Longleftrightarrow\quad \mathbf v\ge\boldsymbol\eta
\]
coordinatewise. For any such divisor, $2s=|\boldsymbol\eta|_X\le|\mathbf v|_X\le2s$ since a facet contains at most two vertices of $X$. Thus $\mathbf v_X=\boldsymbol\eta_X$ and all $W_i$ belong to $\{Q_1,\ldots,Q_{2r}\}$. Their multiplicities $\mu_{Q_1},\ldots,\mu_{Q_{2r}}$ satisfy
\[
\mu_{Q_{2r}} + \mu_{Q_1} = s - r + 1, \qquad \mu_{Q_1} + \mu_{Q_2} = s - r + 1, \qquad \text{and} \qquad \mu_{Q_j} + \mu_{Q_{j+1}} = 1 \quad \text{for } 2 \le j \le 2r-1.
\]
As $\mu_{Q_{2r-1}}+\mu_{Q_{2r}}=1$, there are two possibilities.

\begin{enumerate}
    \item If $\mu_{Q_{2r}} = 1$, then $\mu_{Q_1} = s-r$, $\mu_{Q_{2j}}=1$ for $1\le j\le r$, and $\mu_{Q_{2j+1}}=0$ for $1\le j<r$. 
    \item If $\mu_{Q_{2r}} = 0$, then $\mu_{Q_1} = s-r+1$, $\mu_{Q_{2j+1}}=1$ for $1\le j<r$, and $\mu_{Q_{2j}}=0$ for $1\le j\le r$.
\end{enumerate} 
Both solutions are nonnegative for $s\ge r$. Thus the only minimal generators dividing $M_{\boldsymbol\eta}$ are
\[
 \frac{M_{\boldsymbol\eta}}{bd}\qquad\text{and}\qquad
 \frac{M_{\boldsymbol\eta}}{ac}.
\]
It follows that $\sigma$ is a face of $\mathcal K^{M_{\boldsymbol\eta}}(J(H_r)^s)$ if and only if $\mathbf{x}^\sigma$ divides $bd$ or $ac$. This complex consists of two disjoint edges, $\{a,c\}$ and $\{b,d\}$. Its reduced zeroth homology has dimension one over every field. Lemma~\ref{lem:koszul} gives $\beta_{1,M_{\boldsymbol\eta}}(J(H_r)^s)=1$. This first syzygy has degree $s(2r+1)+2$, and hence the conclusion follows.
\end{proof}

\begin{proof}[Proof of Theorem~\ref{thm_high_power}]
Lemma~\ref{lem_ind_H} proves part~(1), and Proposition~\ref{prop:threshold-low} proves part~(2). Since the powers are equigenerated, $J(H_r)^s$ has a linear resolution for $1\le s<r$. Taking $s=1$ and applying Eagon--Reiner duality \cite{ER} shows that $H_r$ is Cohen--Macaulay over every field. Proposition~\ref{prop:nonlinear-presentation} proves part~(3). Thus the first power that fails to be componentwise linear is the $r$th, so $\nlp(J(H_r))=r$.
\end{proof}

\end{document}